\documentclass[a4paper,11pt, oneside]{amsart}
\usepackage{amsmath}
\usepackage{amsthm}
\usepackage{amssymb}
\usepackage[margin=0.5in]{caption}
\usepackage{comment}
\usepackage{dsfont}
\usepackage{enumitem}
\usepackage{graphicx}
\usepackage{mathrsfs}
\usepackage{mathtools}
\usepackage{nameref}
\usepackage[new]{old-arrows}
\usepackage{seqsplit}
\usepackage{setspace}
\usepackage{stmaryrd}
\usepackage{thmtools}
\usepackage{xurl}
\usepackage{xcolor}
\usepackage{xparse}
\usepackage{pdfpages} 

\usepackage{tikz}
\usetikzlibrary{cd}
\usetikzlibrary{positioning, angles, quotes}

\theoremstyle{plain}
\newtheorem{thm}{Theorem}[section]      \newtheorem*{thm*}{Theorem}

\newtheorem{cor}[thm]{Corollary}        \newtheorem*{cor*}{Corollary}

\newtheorem{prop}[thm]{Proposition}     \newtheorem*{prop*}{Proposition}
\newtheorem{lem}[thm]{Lemma}            \newtheorem*{lem*}{Lemma}

\newtheorem{claim}[thm]{Claim}          \newtheorem*{claim*}{Claim}
        \newtheorem*{exer*}{Exercise}
           \newtheorem*{q*}{Question}
           \newtheorem*{prob*}{Problem}
\newtheorem{conj}[thm]{Conjecture}      \newtheorem*{conj*}{Conjecture}

\theoremstyle{definition}
\newtheorem{defn}[thm]{Definition}      \newtheorem*{defn*}{Definition}

\newtheorem{ex}[thm]{Example}           \newtheorem*{ex*}{Example}
    \newtheorem*{notation*}{Notation}
          \newtheorem*{setup*}{Setup}
		\newtheorem*{const*}{Construction}

\theoremstyle{remark}
\newtheorem{rem}[thm]{Remark}           \newtheorem*{rem*}{Remark}
      \newtheorem*{conv*}{Conventions}

\newtheoremstyle{iremark}
    {0.5em\topsep}   
    {0.5em\topsep}   
    {\upshape}  
    {0pt}       
    {\itshape}  
    {.}         
    {5pt plus 1pt minus 1pt} 
    {\thmname{#1}\thmnumber{ \itshape#2}\thmnote{ (#3)}} 
\theoremstyle{iremark}

\theoremstyle{plain}

\usepackage[hidelinks]{hyperref}

\usepackage[capitalise]{cleveref}  

\Crefname{claim}{Claim}{Claims}
\Crefname{conj}{Conjecture}{Conjectures}
\Crefname{const}{Construction}{Constructions}
\Crefname{cor}{Corollary}{Corollaries}
\Crefname{defn}{Definition}{Definitions}
\Crefname{ex}{Example}{Examples}
\Crefname{lem}{Lemma}{Lemmas}
\Crefname{prop}{Proposition}{Propositions}
\Crefname{q}{Question}{Questions}
\Crefname{prob}{Problem}{Problems}
\Crefname{rem}{Remark}{Remarks}
\Crefname{thm}{Theorem}{Theorems}
\Crefname{manualtheoreminner}{Theorem}{Theorems}

\newcommand{\FP}{\mathtt{FP}}

\newcommand{\UO}{\mathcal{U}}

\newcommand{\C}{\mathbb{C}}

\newcommand{\Q}{\mathbb{Q}}

\newcommand{\Z}{\mathbb{Z}}

\newcommand{\inv}{^{-1}}

\DeclareMathOperator{\cd}{cd}

\DeclareMathOperator{\rk}{rk}

\DeclareMathOperator{\Tor}{Tor}

\newcommand{\vertii}[1]{{\left\vert\kern-0.25ex\left\vert #1 \right\vert\kern-0.25ex\right\vert}}
\newcommand{\vertiii}[1]{{\left\vert\kern-0.25ex\left\vert\kern-0.25ex\left\vert #1 \right\vert\kern-0.25ex\right\vert\kern-0.25ex\right\vert}}

\makeatletter
\newsavebox{\@brx}
\newcommand{\llangle}[1][]{\savebox{\@brx}{\(\m@th{#1\langle}\)}%
  \mathopen{\copy\@brx\mkern2mu\kern-0.9\wd\@brx\usebox{\@brx}}}
\newcommand{\rrangle}[1][]{\savebox{\@brx}{\(\m@th{#1\rangle}\)}%
  \mathclose{\copy\@brx\mkern2mu\kern-0.9\wd\@brx\usebox{\@brx}}}
\makeatother

\newcounter{comments}

\title[Coherence and graphs of groups]{Coherence and graphs of groups}

\author{Pablo S\'anchez-Peralta}
\address[P. S\'{a}nchez-Peralta]{Emmanuel College, University of Cambridge, St Andrew's Street, Cambridge CB2~3AP, United Kingdom}
\email{ps2089@cam.ac.uk}

\begin{document}

\begin{abstract}
	We show that if a group $G$ of cohomological dimension at most $2$ over $\Q$ splits as a graph of groups with coherent vertex groups, then $G$ is coherent provided that its second $L^2$-Betti number vanishes. This confirms a conjecture of Jaikin-Zapirain and Linton for graphs of coherent groups. As a consequence we obtain that the fundamental group of a graph of free groups with vanishing second $L^2$-Betti number is coherent. This partially answers a problem of Wise.
	
	We also introduce and study $L^2$-hierarchies to unify several results on group coherence and cover new cases: if $G$ splits as a tree of free groups with edge groups of rank $2$, then $G$ is coherent. 
\end{abstract}

\maketitle

\section{Introduction}

A group is \emph{coherent} if all its finitely generated subgroups are finitely presented. On the first page of his survey on coherence \cite{Wise_anInvitation}, Wise writes that the ``main goal in this topic is to understand exactly which groups are coherent, and more realistically, to find useful characterizations of coherent groups''. As suggested in \cite[Section 3]{Wise_anInvitation}, coherence is a low-dimensional phenomenon, especially among hyperbolic groups , where all known coherent groups are of cohomological dimension two with the notable exceptions of fundamental groups of closed hyperbolic 3-manifolds \cite{Scott_3mfldCoherence}. Evidence for low dimension was provided in \cite[Theorem 1.5]{FisherLintonPeralta_Coherence}, where it is shown that coherent cubulated hyperbolic locally quasi-convex groups have virtual cohomological dimension at most $2$. The purpose of this article is to give several criteria to detect coherent groups among groups with cohomological dimension at most $2$ over $\Q$ that split as a graph of coherent groups. The underlying phenomenon is the vanishing of the second $L^2$-Betti number. A group $G$ is \emph{locally indicable} if all its non-trivial finitely generated subgroups admit an epimorphism onto $\Z$.

\begin{thm}[\cref{cor: equiv_lind_homcoh,thm: b2_coh}]\label{thm: intro_b2_lind_coh}
	Let $G$ be a group with $\cd_{\Q}(G) \leq 2$ that splits as a graph of groups 
	 $(\{G_v\}_{v\in V(\Gamma)}, \{G_e\}_{e \in E(\Gamma)}; \Gamma)$ where $G_v$ is coherent for every $v \in V(\Gamma)$. If $b_2^{(2)}(G)$ vanishes, then $G$ is coherent and locally indicable. 
\end{thm}

As an application, we give a partial answer to \cite[Problem 9.11]{Wise_anInvitation} that asks which finite graphs of finitely generated free groups are coherent. We recall that the group $F_2 \times F_2$ is incoherent \cite{BaumslagBooneNeumann_Incoherence} and has positive second $L^2$-Betti number.

\begin{cor}[\cref{cor: GFreeG}]\label{cor: intro_free}
	Let $G$ be the fundamental group of a graph of free groups with trivial second $L^2$-Betti number. Then $G$ is coherent.
\end{cor}

Furthermore, we confirm the following conjecture of Jaikin-Zapirain and Linton for graphs of free groups, and more generally for graphs of coherent groups of geometric dimension $2$ with free edge groups.

\begin{conj}[{\cite[Conjecture 3]{JaikinLinton_oneRelCoherence}}]\label{conj: intro}
	Let $G$ be a group of geometric dimension at most $2$ with trivial second $L^2$-Betti number. Then $G$ is coherent.
\end{conj}

In \cite[Theorem A]{Fisher_freebyZ} Fisher showed that for a finitely generated virtually RFRS group of cohomological dimension at most $2$ over $\Q$, the vanishing of the second $L^2$-Betti number implies that the group is virtually free-by-cyclic, and hence, coherent \cite{FeighnHandel_FreeByZCoherent} (the converse also holds \cite[Corollary 1.6]{FisherLintonPeralta_Coherence}). This result generalizes work of Kielak and Linton where the fibring phenomenon was proved for Gromov hyperbolic and virtually compact special groups \cite[Theorem 1.1]{KielakLinton_FbyZ}. 

Eventhough rigidity results of this kind give a strong form of group coherence, our strategy uses the algebraic version of coherence. \emph{Homological coherence} (over $\Q$) is an a priori weaker condition than coherence which says that all finitely generated subgroups of $G$ have the homological finiteness property $\FP_2(\Q)$. In their seminal paper \cite{JaikinLinton_oneRelCoherence}, Jaikin-Zapirain and Linton prove that one-relator groups are coherent by first establishing homological coherence, and then upgrading the algebraic property to full coherence. This will be our strategy for \cref{thm: intro_b2_lind_coh}.

Another approach towards showing that a group splitting as a graph of coherent groups is coherent goes via the finiteness properties of the edge groups. Karras and Solitar showed in \cite{KarrassSolitar1970} that a graph of groups with coherent vertex groups and Noetherian edge groups is coherent. This can be further generalized to the situation where the fundamental group has the \emph{finitely generated intersection property} (f.g.i.p.) relative to each edge group \cite[Theorem 5.3]{Wise_anInvitation}, that is, for any finitely generated subgroup $H$ of $G$ and any edge group $G_e$ the subgroup $H \cap G_e$ is finitely generated. In \cite{Howson_fgip} Howson proved that the intersection of two finitely generated free groups is finitely generated. However, it is not enough that the vertex groups have the f.g.i.p. relative to its own edge groups since $F_2 \times F_2$ is incoherent. Studying the f.g.i.p. for a general graph of groups is quite involved cf. \cite{Cohen_fgip,DLLRW_fgip}. 

With the aim of overcoming these obstructions and establishing a common framework, we introduce and study $L^2$-hierarchies. Let $H$ be a finitely generated subgroup of $G$, we say that $H$ is \emph{$L^2$-independent in} $G$ if the kernel of the map
\[
\UO(G) \otimes_{\Q[H]} I_{\Q[H]} \to \UO(G) \otimes_{\Q[G]} I_{\Q[G]}
\]
has vanishing $L^2$-dimension, where $\mathcal{U}(G)$ is the \emph{ring of unbounded operators affiliated to} $G$ (see \cref{sec: L2Betti}). Roughly speaking, a group $G$ has an \emph{$L^2$-independent hierarchy} if it is obtained from a free group via a finite sequence of amalgamated free products and HNN extensions where the edge group is $L^2$-independent in the vertex group at each step (see \cref{defn: L2_hierar}). This definition is a generalization of the one given in \cite[Definition 4.3]{KielakLinton_FbyZ} where the authors retrict to groups satisfying the Strong Atiyah Conjecture over $\Q$ and only allow the edge groups to be free. Examples of groups that have an $L^2$-independent hierarchy include finite graphs of free groups with $\Z$ edge groups, ICE and limit groups, finite graphs of free abelian groups, finitely generated ascending HNN-extensions of a free group, torsion-free one-relator groups, torsion-free groups with a staggered presentation or finite trees of free groups with edge groups of rank two (see \cref{prop: L2_hierar} for further examples). We show that groups with an $L^2$-independent hierarchy have vanishing second $L^2$-Betti number (\cref{thm: L2_hierar_vanish}) and prove the following.

\begin{thm}[\cref{thm: GG_L2_hierar}] \label{thm: intro_GG_L2_hierar}
	Let $G$ be a group with $\cd_{\Q}(G) \leq 2$ that splits as a graph of groups $(\{G_v\}_{v\in V(\Gamma)}, \{G_e\}_{e \in E(\Gamma)}; \Gamma)$ where $G_v$ is coherent for every $v \in V(\Gamma)$. If $G$ is a directed union of groups with an $L^2$-independent hierarchy, then $G$ is coherent.
\end{thm}

This theorem offers a uniform treatment of the coherence results for groups of rational cohomological dimension $2$ in \cite{KarrassSolitar1970,Droms_coherence,KM_limit,Sela_Limit,FeighnHandel_FreeByZCoherent,JaikinLinton_oneRelCoherence}, in addition to provide new answers to the question of Wise for graphs of free groups \cite[Problem 9.11]{Wise_anInvitation}.

\begin{cor}[\cref{cor: coh_F2}] \label{cor: intro_coh_F2}
	Let $G$ split as a tree of free groups with edge groups of finite rank at most $2$. Then $G$ is coherent.
\end{cor}

The above result stands in contrast to \cite[Theorem 6.1]{KrophollerWalsh_Incoh} where the authors show that every group of the form $F_n \rtimes F_m$ with $n = 2$ is incoherent.

\subsection{Organization of the paper} 

In \cref{sec: L2Betti} we outline the necessary preliminaries on $L^2$-invariants and graphs of rings. In \cref{sec: GG}  we show how graphs of rings can be used to prove \cref{thm: intro_b2_lind_coh}. As a consequence we obtain \cref{cor: intro_free}. In \cref{sec: hierar} we introduce $L^2$-hierachies (\cref{defn: L2_hierar,defn: elem_L2_hierar}) and study its $L^2$-Betti numbers (\cref{thm: L2_hierar_vanish}). The upshot of this section is \cref{thm: intro_GG_L2_hierar} which shows that $L^2$-independent hierachies detect group coherence. We conclude the section with several applications incluiding \cref{cor: intro_coh_F2}.

\subsection{Acknowledgments and AI disclosure} 

The author is supported by a Research Fellowship from Emmanuel
College, Cambridge, and the grants \seqsplit{PID2024-155800NB-C33} and \seqsplit{EUR2025-164928} of the Ministry of Science, Innovation and Universities of Spain.
No form of AI was used in the development of the results nor in the writeup of the article.

\section{\texorpdfstring{$L^2$}{L²}-Betti numbers and graphs of rings} \label{sec: L2Betti}

Throughout, rings are assumed to be associative and unital, ring homomorphisms preserve the unit and modules are left modules unless otherwise specified. We use $R^{\times}$ to denote the multiplicative group of units in a ring $R$.

Let $R$ be a subring of $S$, the \emph{division closure} of $R$ in $S$, denoted $\mathrm{Div}(R \subseteq S)$, is the smallest subring of $S$ containing $R$ that is unit closed. More precisely, if 
\[
	r \in \mathrm{Div}(R \subseteq S) \cap S^{\times},
\]
then $r\inv \in \mathrm{Div}(R \subseteq S)$. 

We recall that the \emph{augmentation ideal} of the group ring $R[G]$ is the two-sided ideal $I_{R[G]}$ defined as the kernel of the \emph{augmentation map} $\varepsilon_{R}$ from $R[G]$ to $R$ that sends $\sum_{g \in G} a_g g$ to $\sum_{g \in G} a_g$. We say that $G$ is of type $\FP_2(R)$ if $I_{R[G]}$ is a finitely presented $R[G]$-module. We say that $\cd_R(G) \leq 2$ if there are projective $R[G]$-modules $P_1$ and $P_2$ such that
\[
	0 \to P_2 \to P_1 \to I_{R[G]} \to 0 
\]
is exact. If $H$ is a subgroup of $G$, we denote by $^G I_{R[H]}$ the $R[G]$-submodule of $R[G]$ generated by $I_{R[H]}$.

The following is a brief review of $L^2$-Betti numbers, emphasizing what will be important for us. We refer the reader to \cite{Luck02} for more background on $L^2$-invariants. Let $G$ be a countable group and let $\ell^2(G)$ denote the Hilbert space of complex series in elements of $G$ with square-summable coefficients. The left and right multiplication actions of $G$ on itself extend to left and right actions of $G$ on $\ell^2(G)$. We can further extend the right action of $G$ on $\ell^2(G)$ to an action of $\C[G]$ on $\ell^2(G)$, and hence consider $\C[G]$ as a subalgebra of $\mathcal{B}(\ell^2(G))$, namely the {\it bounded linear operators on} $\ell^2(G)$. The {\it group von Neumann algebra} $\mathcal N(G)$ of $G$ is the algebra of bounded operators on $\ell^2(G)$ that commute with the left action of $G$. Note that $\mathcal N(G)$ contains the complex group algebra $\C[G]$. The ring $\mathcal{N}(G)$ is a finite von Neumann algebra. Moreover, $\mathcal{N}(G)$ satisfies the left (and right) Ore condition with respect to the set of non-zero-divisors (a result proved by S. K. Berberian in \cite{Berberian82}). We denote by $\mathcal{U}(G)$ the left (resp. right) classical ring of fractions named the {\it ring of unbounded operators affiliated to} $G$. Using the trace functional of $\mathcal{N}(G)$, one can define a dimension function on all $\mathcal{N}(G)$-modules (see \cite[Chapters 6.1 and 6.2]{Luck02}), which can be further extended to all $\UO(G)$-modules (see \cite[Chapter 8.3]{Luck02}), and define for every non-negative integer $n$ the $n$th \emph{$L^2$-Betti number} of $G$ to be
\[
	b_n^{(2)}(G) := \dim_{\UO(G)} H_n(G; \UO(G)).
\]
Importantly for us, the $L^2$-dimension $\dim_{\UO(G)}$ is additive and faithful over projective $\UO(G)$-modules (cf. \cite[Theorem 8.29]{Luck02}). We will use the following generalization.

\begin{lem} \label{lem: trivial_module}
	Let $M$ be an $\UO(G)$-submodule of a projective $\UO(G)$-module $P$. Assume that $\dim_{\UO(G)}(M)$ vanishes. Then $M$ is the trivial module.
\end{lem}
\begin{proof}
	Let $m \in M$ and set $L$ to be the $\UO(G)$-submodule generated by $m$. By exacteness of dimension 
	\[
		0 = \dim_{\UO(G)}(M) \geq \dim_{\UO(G)}(L).
	\]
	Now, since $\UO(G)$ is a von Neumann regular ring \cite[Theorem 8.22(3)]{Luck02} and $L$ is a finitely generated $\UO(G)$-submodule of $P$, $L$ is a projective $\UO(G)$-module by \cite[Corollary 1.2]{GoodearlvNr}. Therefore, since the $L^2$-dimension is faithful over projective modules, we conclude that $m = 0$, and hence that $M$ is the trivial module.
\end{proof}

Given a subfield $K$ of $\C$, the \emph{Linnell ring over $K$}, denoted $\mathcal{D}(K[G])$, is the division closure of $K[G]$ in $\mathcal{U}(G)$. Our interest in this ring lies in the following conjecture.

\begin{conj}[The Strong Atiyah Conjecture over $K \subseteq \C$]
	Let $G$ be a torsion-free countable group, and let $K$ be a subfield of $\C$. The Linnell ring $\mathcal{D}(K[G])$ is a division ring.
\end{conj}

Linnell and Schick showed that this statement is equivalent to the usual formulation of the Strong Atiyah Conjecture in terms of the von Neumann dimension function (see \cite[Lemma 12.3]{LinnellZeroDivc} and \cite[Lemma 3]{SchickIntegrality}). Eventhough the Strong Atiyah Conjecture over $\Q$ has been established for many large classes of groups, incluiding the class of locally indicable groups  \cite{JaikinLopez_Atiyah}, and is closed under taking free products \cite{SP_Atiyah}, barely nothing is known at the moment for a general graph of groups.

Given a (not necessarily simplicial) connected graph $\Gamma$, write $V(\Gamma)$ for its vertex set and $E(\Gamma)$ for its edge set. We will use the notation $\mathscr G = (\{G_v\}_{v \in V(\Gamma)}, \{G_e\}_{e \in E(\Gamma)}; \Gamma)$ for the data of a \emph{graph of groups} with vertex groups $G_v$, edge groups $G_e$, and underlying graph $\Gamma$. The \emph{fundamental group} of the graph of groups $\mathscr G$ is denoted by $\pi_1(\mathscr G)$; it generalizes amalgams (the case where $\Gamma$ is a single edge with two endpoints) and HNN extensions of groups (the case where $\Gamma$ is a loop with one edge). We refer the reader to \cite{Serre_arbres} for details on graphs of groups and their fundamental groups.

Graphs of rings are defined in complete analogy with graphs of groups. The amalgamated product of rings over a common subring was studied extensively by Bergman in \cite{Bergman_Coprod}, and the HNN-extension of rings was introduced and studied by Dicks in \cite{Dicks_HNN}. We refer the reader to \cite[Section 3]{FisherPeralta_Kaplansky'sZD3mfld} for details on graphs of rings. 

A natural construction of graphs of rings arises when a group splits as a graph of torsion-free groups satisfying the Strong Atiyah Conjecture over $\Q$ \cite[Corollary 3.12]{FisherPeralta_Kaplansky'sZD3mfld}. More concretely, it is shown in \cite{Linnell_localizations} (see the discussion after Problem 4.5) that elements in different cosets of $H$ in $G$ are right $\UO(H)$-linearly independent in $\UO(G)$. Thus, if $G$ is a torsion-free group satisfying the Strong Atiyah Conjecture over $\Q$, $\mathcal{D}(\Q[H])$ is naturally a subring of $\mathcal{D}(\Q[G])$. Therefore, the graph of groups $\mathscr G = (\{G_v\}_{v \in V(\Gamma)}, \{G_e\}_{e \in E(\Gamma)}; \Gamma)$ induces naturally a graph of rings given by the Linnell division rings and its natural inclusions
\[
	R_{\pi_1(\mathscr G)} := ( \{ \mathcal{D}(\Q[G_v])\}_{v \in V(\Gamma)}, \{ \mathcal{D}(\Q[G_e])\}_{e \in E(\Gamma)} ; \Gamma),
\]
which in addition comes with the following commutative diagram
\[
\begin{tikzcd}
	R_{\pi_1(\mathscr G)} \arrow[rr] &  & \UO(\pi_1(\mathscr G)) \\ 
	& \Q[\pi_1(\mathscr G)] \arrow[ul] \arrow[ur] &
\end{tikzcd}.
\]


\section{Graphs of coherent groups} \label{sec: GG}

In this section we prove that for groups of cohomological dimension at most $2$ over $\Q$ that split as a graph of coherent groups, the vanishing of the second $L^2$-Betti number is a sufficient condition to preserve group coherence. Our strategy is as follows. Given a group $G$ that splits as a graph of groups $(\{G_v\}_{v\in V(\Gamma)}, \{G_e\}_{e \in E(\Gamma)}; \Gamma)$, first we prove that $G$ is homologically coherent, and second we use \cite[Theorem 1.3]{JaikinLinton_oneRelCoherence} to upgrade the homological condition to group coherence. We begin by recording a result that it is essentially contained in the proof of \cite[Theorem 3.11]{JaikinLinton_oneRelCoherence}.

\begin{prop}\label{prop: hom_coh_lind}
	Let $G$ be a group with $\cd_{\Q}(G) \leq 2$ and vanishing second $L^2$-Betti number. If $G$ is homologically coherent, then $G$ is locally indicable.
\end{prop}
\begin{proof}
	Let $H$ be a finitely generated non-trivial subgroup of $G$. Since $\cd_{\Q}(G) \leq 2$ and $G$ is homologically coherent, there is an exact sequence
	\[
		0 \to P_2 \xrightarrow{\varphi} P_1 \to I_{\Q[H]} \to 0,
	\]
	where both $P_1$ and $P_2$ are finitely generated projective $\Q[H]$-modules. Then, by \cite[Theorem 8]{Eckmann_StrongBass} for $i = 1,2$
	\[
		\dim_{\Q}(\Q \otimes_{\Q[H]} P_i) = \dim_{\UO(H)}(\UO(H) \otimes_{\Q[H]} P_i).
	\]
	Therefore, 
	\[
		b_1(H) = 1 + b_2(H) + b_1^{(2)}(H) - b_2^{(2)}(H) - b_0^{(2)}(H).
	\]
	Since $b_2^{(2)}(G) = 0$, then $b_2^{(2)}(H) = 0$ by \cite[Theorem 3.9]{JaikinLinton_oneRelCoherence}. Thus,
	\[
		b_1(H) = 1 + b_2(H) + b_1^{(2)}(H) - b_0^{(2)}(H)  \geq 1 - b_0^{(2)}(H) > 0
	\]
	because $H$ is non-trivial. Hence, $H$ is indicable, and so $G$ is locally indicable.
\end{proof}

\begin{cor} \label{cor: equiv_lind_homcoh}
	Let $G$ be a group with $\cd_{\Q}(G) \leq 2$ and vanishing second $L^2$-Betti number. Then the following are equivalent:
	\begin{enumerate}[label=(\roman*)]
		\item $G$ is locally indicable;
		\item $G$ is homologically coherent.
	\end{enumerate}
\end{cor}
\begin{proof}
	The direction $(i)$ implies $(ii)$ is \cite[Theorem 1.2]{JaikinLinton_oneRelCoherence}, and the reverse direction is \cref{prop: hom_coh_lind}.
\end{proof}

The following result offers a generalization of \cite[Theorem 3.11]{JaikinLinton_oneRelCoherence} for graphs of groups since it does not rely on the Strong Atiyah Conjecture.

\begin{thm}\label{thm: b2_local_ind}
    Let $G$ be a group with $\cd_{\Q}(G) \leq 2$ that splits as a graph of groups
    $(\{G_v\}_{v\in V(\Gamma)}, \{G_e\}_{e \in E(\Gamma)}; \Gamma)$ where $G_v$ is homologically coherent for every $v \in V(\Gamma)$. If $b_2^{(2)}(G)$ vanishes, then $G$ is homologically coherent.
\end{thm}
\begin{proof}
    First, note that $G_v$ is locally indicable for every $v \in V(\Gamma)$. Indeed, for each $v \in V(\Gamma)$,  $b_2^{(2)}(G_v)$ is trivial by \cite[Theorem 3.9]{JaikinLinton_oneRelCoherence}, and hence $G_v$ is locally indicable according to \cref{prop: hom_coh_lind}. In particular, each $G_v$ satisfies the Strong Atiyah Conjecture over $\Q$ by \cite{JaikinLopez_Atiyah}.
    
    Now let $H$ be a finitely generated non-trivial subgroup of $G$. Consider the exact sequence
    \begin{equation} \label{eqtn: augmentation_H}
        0 \to P_2 \xrightarrow{\varphi} P_1 \to I_{\Q[H]} \to 0,
    \end{equation}
    where $P_1$ is a finitely generated free $\Q[H]$-module. We will show that $P_2$ is a finitely generated $\Q[H]$-module. 
    
    Observe that $P_2$ is a projective $\Q[H]$-module being $\cd_{\Q}(H) \leq 2$. Now, by \cite[Theorem 3.9]{JaikinLinton_oneRelCoherence} $b_2^{(2)}(H)$ vanishes. Hence, by \cref{lem: trivial_module} we get that
    \[
        \{0\} = \Tor_1^{\Q[H]}\left(\UO(H), I_{\Q[H]}\right) \subseteq \UO(H) \otimes_{\Q[H]} P_2.
    \]
    From the action of $H$ on the Bass-Serre tree of $G$, we get that $H$ is also the fundamental group of a graph of locally indicable groups, namely $\mathscr{H}_{\Gamma_H} = (\{H_v\}_{v\in V(\Gamma_H)}, \{H_e\}_{e \in E(\Gamma_H)}; \Gamma_H)$. Consider the corresponding graph of Linnell division rings
    \[
    	R_H = ( \{ \mathcal{D}(\Q[H_v])\}_{v \in V(\Gamma_H)}, \{ \mathcal{D}(\Q[H_e])\}_{e \in E(\Gamma_H)}; \Gamma_H).
    \]
    Extending scalars on \cref{eqtn: augmentation_H} we get the exact sequence
    \begin{equation} \label{eqtn: fir_GG}
        \begin{aligned}
            0 \to \Tor_1^{\Q[H]}(R_H, I_{\Q[H]}) & \to R_H \otimes_{\Q[H]} P_2 \\
            & \xrightarrow{1 \otimes \varphi} R_H \otimes_{\Q[H]} P_1 \to R_H \otimes_{\Q[H]} I_{\Q[H]} \to 0.
        \end{aligned}
    \end{equation}

    \begin{claim}\label{claim: fir_vanishing}
        We have that $\Tor_1^{\Q[H]}(R_H, I_{\Q[H]}) = \{0\}$.
    \end{claim}
    \begin{proof}
        Denote by $L$ the $R_H$-module given by the image of $1 \otimes \varphi$. By \cite[Remark 3.7 \& Theorem 3.10]{FisherPeralta_Kaplansky'sZD3mfld} $R_H$ is a semifir, that is, every finitely generated submodule of a free module is free. In particular, $L$ is a flat $R_H$-module being an $R_H$-submodule of the free $R_H$-module $R_H \otimes_{\Q[H]} P_1$. Recall that the diagram 
        \[
			\begin{tikzcd}
                R_H \arrow[rr] &  & \UO(H) \\ 
                & \Q[H] \arrow[ul] \arrow[ur] &
			\end{tikzcd}
		\]
        commutes. Thus, extending scalars on \cref{eqtn: fir_GG} we get the following exact sequences 
        \begin{equation*}
            \begin{aligned}
                0  \to \Tor_1^{R_H}(\UO(H),& \ R_H \otimes_{\Q[H]} I_{\Q[H]})  \to \UO(H) \otimes_{R_H} L \\
                & \to \UO(H) \otimes_{\Q[H]} P_1 \to \UO(H) \otimes_{\Q[H]} I_{\Q[H]} \to 0,
            \end{aligned}
        \end{equation*}
        and
        \begin{equation*}
            \begin{aligned}
                0 \to \UO(H) \otimes_{R_H} \Tor_1^{\Q[H]}(R_H,& \ I_{\Q[H]}) \to \UO(H) \otimes_{\Q[H]} P_2 \\
                & \to \UO(H) \otimes_{R_H} L  \to 0.
            \end{aligned}
        \end{equation*}
        From these two sequences, we conclude that the map 
        \begin{equation}\label{eqtn: map_P1_P2}
        	\UO(H) \otimes_{\Q[H]} P_2 \to \UO(H) \otimes_{\Q[H]} P_1
        \end{equation}
        factors through $\UO(H) \otimes_{R_H} L$. But \cref{eqtn: map_P1_P2} is injective since the module $\Tor_1^{\Q[H]}(\UO(H), I_{\Q[H]})$ vanishes. Hence,
        \[
            \UO(H) \otimes_{R_H} \Tor_1^{\Q[H]}(R_H, I_{\Q[H]}) = \{0\}.
        \]
        From this we conclude that $\Tor_1^{\Q[H]}(R_H, I_{\Q[H]})$ actually vanishes. Indeed, $R_H$ has global dimension at most $1$ by \cite[Corollary 2.5]{Bergman_Coprod} and \cite[Theorem 1]{Dicks_HNN}, and thus, by \cref{eqtn: fir_GG} $\Tor_1^{\Q[H]}(R_H, I_{\Q[H]})$ is a projective $R_H$-module. Moreover, every semifir is projective-free according to \cite[Corollary 2.3.4]{Cohn06FIR}, so $\Tor_1^{\Q[H]}(R_H, I_{\Q[H]})$ is a free $R_H$-module. Therefore, the above vanishing yields the claim. 
    \end{proof}
    Hence, from \cref{eqtn: fir_GG} and \cref{claim: fir_vanishing}, we conclude that $R_H \otimes_{\Q[H]} P_2$ is a projective, and thus free by \cite[Corollary 2.3.4]{Cohn06FIR}, $R_H$-submodule of $R_H \otimes_{\Q[H]} P_1$. Now recall that $b_2^{(2)}(H) = 0$, so extending scalars to $\UO(H)$ on \cref{eqtn: fir_GG} yields
    \[
        0  \to \UO(H) \otimes_{R_H} (R_H \otimes_{\Q[H]} P_2) \to \UO(H) \otimes_{\Q[H]} P_1 \to \UO(H) \otimes_{\Q[H]} I_{\Q[H]} \to 0.
    \]
    By exactness of the $L^2$-dimension and faithfulness over projective $\UO(H)$-modules, we get that $R_H \otimes_{\Q[H]} P_2$ is a finitely generated free $R_H$-module. But then, by \cite[Lemma 4]{LinnellLuckSchick_OreCond} $P_2$ is a finitely generated $\Q[H]$-module as we wanted. This shows that $G$ is homologically coherent.
\end{proof}

\begin{rem}
	Note that the proof still works if one only assumes that for each $v \in V(\Gamma)$ the group $G_v$ is torsion-free and satisfies the Strong Atiyah Conjecture over $\Q$. However, these a priori weaker conditions are equivalent to the condition that $G_v$ is locally indicable due to \cite[Theorem 3.11]{JaikinLinton_oneRelCoherence} since $b_2^{(2)}(G_v)$ also vanishes by \cite[Theorem 3.9]{JaikinLinton_oneRelCoherence}, and hence equivalent to homological coherence by \cref{cor: equiv_lind_homcoh}.
\end{rem}

\begin{thm}\label{thm: b2_coh}
	Let $G$ be a group with $\cd_{\Q}(G) \leq 2$ that splits as a graph of groups $(\{G_v\}_{v\in V(\Gamma)}, \{G_e\}_{e \in E(\Gamma)}; \Gamma)$ where $G_v$ is coherent for every $v \in V(\Gamma)$. If $b_2^{(2)}(G)$ vanishes, then $G$ is coherent.
\end{thm}
\begin{proof}
	By \cref{thm: b2_local_ind} $G$ is homologically coherent. Moreover, from the action of $G$ on its Bass--Serre tree, we conclude by \cite[Theorem 1.3]{JaikinLinton_oneRelCoherence} that $G$ is coherent.
\end{proof}

As a direct consequence we get the following result for graphs of free groups that partially answers \cite[Problem 9.11]{Wise_anInvitation}.

\begin{cor}\label{cor: GFreeG}
	Let $G$ be the fundamental group of a graph of free groups with vanishing second $L^2$-Betti number. Then $G$ is coherent.
\end{cor}


\section{\texorpdfstring{$L^2$}{L²}-hierarchies} \label{sec: hierar}

In this section we introduce and study $L^2$-hierarchies, and show that they can be used to detect group coherence. Let $H$ be a finitely generated subgroup of $G$, we say that $H$ is \emph{$L^2$-independent in} $G$ if the kernel of the map
\[
	\UO(G) \otimes_{\Q[H]} I_{\Q[H]} \to \UO(G) \otimes_{\Q[G]} I_{\Q[G]}
\]
has vanishing $L^2$-dimension. This notion originally introduced by Jaikin-Zaparain and Antol\'in in \cite{AntolinJaikin_Hanna} to extend beyond free groups the Strengthened Hanna Neumann Conjecture, has recently been instrumental in establising several results of various flavours \cite{KielakLinton_FbyZ,Jaikin_l2rigid,JaikinKudlinskaSanchez_Thurston}. We will show that $L^2$-independence also plays a role in group coherence. 

\begin{defn}\label{defn: L2_hierar}
	Let $\mathcal{G}_0$ denote the class of free groups. For $n \geq 0$, let $\mathcal{G}_{n+1}$ denote the class of groups $G$ such that $G \cong A *_C$ or $G \cong A *_C B$ where $A, B, C \in \mathcal{G}_{n}$ and such that $C$ is $L^2$-independent in $A$. For $n \geq 0$, we say that a group $G \in \mathcal{G}_n$ has an \emph{$L^2$-independent hierarchy of length $n$}. If $G \in \mathcal{G}_n$ for some $n$, then $G$ has an \emph{$L^2$-independent hierarchy}.
\end{defn}

It follows from \cite[Lemma 2.2]{KielakLinton_FbyZ} that this definition is a generalization of the one given in \cite[Definition 4.3]{KielakLinton_FbyZ} where the authors retrict to groups satisfying the Strong Atiyah Conjecture over $\Q$ and only allow the group $C$ to be free. Indeed, if for a subgroup $H$ of $G$ the map
\[
	\mathcal{D}(\Q[G]) \otimes_{\Q[H]} I_{\Q[H]} \to \mathcal{D}(\Q[G]) \otimes_{\Q[G]} I_{\Q[G]}
\]
is injective, then extending scalars over the division ring $\mathcal{D}(\Q[G])$ yields the injective map
\[
	\UO(G) \otimes_{\Q[H]} I_{\Q[H]} \to \UO(G) \otimes_{\Q[G]} I_{\Q[G]}.
\]

We introduce another natural hierarchy in this context that contains a wide range of familiar examples.

\begin{defn}\label{defn: elem_L2_hierar}
	Let $\mathcal{G}_0$ denote the class of free groups. For $n \geq 0$, let $\mathcal{G}_{n+1}$ denote the class of groups $G$ such that $G \cong A *_C$ or $G \cong A *_C B$ where $A, B, C \in \mathcal{G}_{n}$ and such that $C$ has vanishing first $L^2$-Betti number. For $n \geq 0$, we say that a group $G \in \mathcal{G}_n$ has an \emph{elementary $b_1^{(2)}$-hierarchy of length $n$}. If $G \in \mathcal{G}_n$ for some $n$, then $G$ has an \emph{elementary $b_1^{(2)}$-hierarchy}.
\end{defn}

We remark that the condition $b_1^{(2)}(C) = 0$ is very flexible. For instance, every amenable group (not necessarily with the f.g.i.p.) or any group with property $(T)$ has vanishing first $L^2$-Betti number \cite{CheegerGromov_Amen,Shalom_T}. In addition, there is a well-developed body of vanishing criteria for the first $L^2$-Betti number of a group (see, for instance, \cite{Gab02,SP_L2}). Let us recall some families of groups and show that they admit an elementary $b_1^{(2)}$-hierarchy.

\begin{ex}
	An \emph{elementary hierarchy} in the sense of Hagen and Wise \cite{HagenWise_Hierarchy}, is a hierarchy as above in which the associated subgroup $C$ is either trivial or infinite cyclic. Finite graphs of free groups with $\Z$ edge groups have an elementary hierarchy. It is clear that any group with an elementary hierarchy has an elementary $b_1^{(2)}$-hierarchy.
\end{ex}

\begin{ex}
	Let $G'$ be a group and $Z \subseteq G'$ the centralizer of an element. Then the group $G := G' *_Z (Z \times \Z^n)$ is said to be obtained from $G'$ by \emph{extension of a centralizer}. The class of groups \emph{ICE} is defined as the smallest class of groups containing all finitely generated free groups that is closed under extension of centralizers. According to \cite[Remark 1.14]{Wilton_Hall}, in the construction of ICE $Z$ can be always assumed to be infinite cyclic. 
	
	By a result of Kharlampovich and Miasnikov \cite{KM_limit} a finitely generated group $G$ is a limit group if and only if it is a subgroup of an ICE group. Moreover, Sela proved in \cite{Sela_Limit} that limit groups can be built from free abelian groups by repeatedly taking free products, and amalgamations and HNN-extensions over cyclic edge groups. Hence, ICE groups and limit groups have an elementary $b_1^{(2)}$-hierarchy.
\end{ex}

\begin{ex}
	Finite graphs of free abelian groups is another class of groups widely studied in geometric group theory. It is a classical result that RAAGs with a chordal defining graph, that is, each circuit of the graph of length greater than three has a chord, split as a graph of free abelian groups. Clearly, these groups have an elementary $b_1^{(2)}$-hierarchy.
\end{ex}

A finitely generated subgroup $H$ of a free group $F$ is called \emph{compressed} if for any finitely generated subgroup $L$ of $F$ containing $H$, $\rk(H) \leq \rk(L)$. More generally, a finitely generated subgroup $H$ of a group $G$ is called \emph{$L^2$-compressed} if for any finitely generated subgroup $L$ of $G$ containing $H$, $b_1^{(2)}(H) \leq b_1^{(2)}(L)$. 

\begin{prop}\label{prop: L2_hierar}
	The following groups have an $L^2$-independent hierarchy:
	\begin{enumerate}[label=(\roman*)]
		\item Torsion-free one-relator groups.
		\item Torsion-free groups with staggered presentations.
		\item Finitely generated ascending HNN-extensions of a free group.
		\item Groups that have an elementary $b_1^{(2)}$-hierarchy.
		\item Finite trees of free groups where every edge group $F_e$ is compressed in all its adjacent vertex groups.
		\item Finite trees of torsion-free virtually free-by-cyclic groups where every edge group $G_e$ is $L^2$-compressed in all its adjacent vertex groups.
	\end{enumerate}
\end{prop}
\begin{proof}
	The proof of $(i), (ii)$ and $(iii)$ is due to Kielak and Linton \cite[Example 4.6 \& 4.7]{KielakLinton_FbyZ} since they proved that Magnus subgroups of one-relator groups are $L^2$-independent. For $(iv)$ note that the vanishing of $b_1^{(2)}$ inmediately yields the $L^2$-independence condition. Finally for $(v)$ and $(vi)$, it was proved in \cite[Corollary 1.2]{Jaikin_l2rigid} for free groups and in \cite[Theorem 1.4]{JaikinKudlinskaSanchez_Thurston} for torsion-free virtually free-by-cyclic groups, that every $L^2$-compressed subgroup is $L^2$-independent.
\end{proof}

Our interest in $L^2$-independent hierarchies lies in the next result.

\begin{thm}\label{thm: L2_hierar_vanish}
	Let $G$ be a non-trivial group with an $L^2$-independent hierarchy. Then $b_i^{(2)}(G)$ vanishes for all $i \neq 1$.
\end{thm}
\begin{proof}
	We argue by induction on the length $n$ of the hierarchy. If $G \in \mathcal{G}_0$, then $G$ is a free group, and hence $b_i^{(2)}(G)$ vanishes for all $i \neq 1$ if $G$ is non-trivial. Assume now that $G \in \mathcal{G}_{n+1}$ for $n \geq 0$. Then, either $G \cong A *_C B$ or $G \cong A *_C$ where $A, B, C \in \mathcal{G}_{n }$ and $C$ is $L^2$-independent in $A$. Since the torsion of $G$ comes from conjugates of $A$ or $B$, it is clear that $b_0^{(2)}(G)$ vanishes if $G$ is non-trivial. Let us show that $b_i^{(2)}(G)$ is trivial for $i \geq 2$. Consider first the amalgamated free product case. Then by \cite{LewinAugmen} we have the following exact sequence of augmentation ideals 
	\[
		0 \to ^G I_{\Q[C]} \to ^G I_{\Q[A]} \oplus ^G I_{\Q[B]} \to I_{\Q[G]} \to 0
	\]
	where the maps are given by the diagonal inclusion and the difference of both summands respectively. Extending scalars to $\UO(G)$ and using the induction hypothesis on $A$ and $B$, we get that $b_2^{(2)}(G)$ agrees with the $L^2$-dimension of
	\[
		\ker \left( \UO(G) \otimes_{\Q[C]} I_{\Q[C]} \to \UO(G) \otimes_{\Q[A]} I_{\Q[A]} \oplus \UO(G) \otimes_{\Q[B]} I_{\Q[B]} \right).
	\]
	Hence, the fact that $C$ is $L^2$-independent in $A$ and $\UO(A)$ is a von Neumann regular ring, and so every $\UO(A)$-module is flat \cite[Corollary 1.13]{GoodearlvNr}, imply that $b_2^{(2)}(G)$ is trivial. The vanishing of $b_i^{(2)}(G)$ for $i \geq 3$ follows from the long exact sequence on homology with coefficients in $\UO(G)$ using the induction hypothesis on $A,B$ and $C$.
	
	Let us consider now the case where $G$ is an HNN-extension and let $N$ be the normal subgroup generated by $A$ in $G$. Note that $G / N$ is an infinite cyclic group. So according to \cite[Th\'eor\`eme 6.6]{Gab02}, it is enough to show that $b_i^{(2)}(N)$ is finite for $i \geq 2$. We will show that $b_i^{(2)}(N)$ vanishes for $i \geq 2$. First, $N$ splits as a line of groups of the form
	\[
		\cdots A^{-t} *_{C^{-t}} A *_C A^t *_{C^t} \cdots
	\]
	Second, $C$ is $L^2$-independent in $A$ and both $b_i^{(2)}(A)$ and $b_i^{(2)}(C)$ vanish for all $i \geq 2$ by induction hypothesis. Therefore, the same argument as in the amalgamated free product case shows that $b_i^{(2)}(N)$, and hence $b_i^{(2)}(G)$, vanishes for all $i \geq 2$.
\end{proof}

\begin{rem}
	Whether a general graph of groups has an $L^2$-independent hierarchy is a subtle question, but \cref{thm: L2_hierar_vanish} provides an obstruction. For instance, no $F_n \rtimes F_m$ group for $n, m \geq 2$ admits an $L^2$-independent hierarchy.
\end{rem}

The next result offers a uniform treatment towards showing group coherence among the following classes of groups of cohomological dimension at most $2$ over $\Q$: graphs of free groups with cyclic edge groups \cite{KarrassSolitar1970}, RAAGs with chordal defining graph \cite{Droms_coherence}, ICE and limit groups \cite{KM_limit, Sela_Limit}, free-by-cyclic groups \cite{FeighnHandel_FreeByZCoherent}, one-relator groups and groups with staggered presentations \cite{JaikinLinton_oneRelCoherence}, in addition to provide new results (see \cref{cor: coh_F2}).

\begin{thm} \label{thm: GG_L2_hierar}
	Let $G$ be a group with $\cd_{\Q}(G) \leq 2$ that splits as a graph of groups $(\{G_v\}_{v\in V(\Gamma)}, \{G_e\}_{e \in E(\Gamma)}; \Gamma)$ where $G_v$ is coherent for every $v \in V(\Gamma)$. If $G$ is a directed union of groups with an $L^2$-independent hierarchy, then $G$ is coherent.
\end{thm}
\begin{proof}
	It follows from \cref{thm: L2_hierar_vanish} that $b_2^{(2)}(G)$ vanishes. Therefore, $G$ is coherent according to \cref{thm: b2_coh}.
\end{proof}

We obtain the following consequences.

\begin{cor}\label{cor: F_l2ind}
	Let $G$ be a group that splits as a tree of free groups $(\{F_v\}_{v\in V(\Gamma)}, \{F_e\}_{e \in E(\Gamma)}; \Gamma)$ where every edge group $F_e$ is compressed in all its adjacent vertex groups. Then $G$ is coherent.
\end{cor}
\begin{proof}
	According to \cref{prop: L2_hierar}, $G$ is a directed union of groups that have an $L^2$-independent hierarchy. Thus, $G$ is coherent by \cref{thm: GG_L2_hierar}.
\end{proof}

\begin{cor}\label{cor: coh_F2}
	Let $G$ split as a tree of free groups with edge groups of finite rank at most $2$. Then $G$ is coherent.
\end{cor}
\begin{proof}
	Note that every subgroup of a free group of rank at most $2$ is automatically compressed. Therefore, $G$ is coherent by \cref{cor: F_l2ind}.
\end{proof}

The above result stands in contrast to \cite[Theorem 6.1]{KrophollerWalsh_Incoh} where the authors show that every group of the form $F_n \rtimes F_m$ with $n = 2$ is incoherent.

We note that if one wants to study the coherence of a group $G$ with $\cd_{\Q}(G) \leq 2$ that splits as a graph of groups $(\{G_v\}_{v\in V(\Gamma)}, \{G_e\}_{e \in E(\Gamma)}; \Gamma)$, for each $v \in V(\Gamma)$ the vertex group $G_v$ must be coherent to begin with. To the best of the author's knowledge, there is currently no coherent group of cohomological dimension at most $2$ over $\Q$ with non-vanishing second $L^2$-Betti number; in fact, \cite[Conjecture 1]{FisherLintonPeralta_Coherence} predicts there is no such group. Therefore, the assumption that $b_2^{(2)}(G_v)$ vanishes for each $v \in V(\Gamma)$ seems reasonable (and even perhaps superfluous) in this context.

\begin{cor}\label{cor: b1_zero}
	Let $G$ be a group with $\cd_{\Q}(G) \leq 2$ that splits as a graph of groups 
	$(\{G_v\}_{v\in V(\Gamma)}, \{G_e\}_{e \in E(\Gamma)}; \Gamma)$ where $G_v$ is coherent and $b_2^{(2)}(G_v)$ vanishes for every $v \in V(\Gamma)$. If $b_1^{(2)}(G_e)$ vanishes for every $e \in E(\Gamma)$, then $G$ is coherent.
\end{cor}
\begin{proof}
	The same argument in the proof of \cref{thm: L2_hierar_vanish} applies here since we only used the fact that free groups have vanishing second $L^2$-Betti number. Thus, we conclude that $b_2^{(2)}(G)$ vanishes, and therefore, $G$ is coherent by \cref{thm: b2_coh}.
\end{proof}

As we mentioned, Cheeger and Gromov proved in \cite{CheegerGromov_Amen} that amenable groups have vanishing first $L^2$-Betti number. In particular, \cref{cor: b1_zero} applies whenever the edge groups are amenable. We remark that there are locally indicable and amenable groups of cohomological dimension $2$ over $\Q$ that are coherent but not Noetherian, for instance the Baumslag--Solitar groups $BS(1,n)$ with $\lvert n \rvert > 1$. Thus, our hope is that \cref{cor: b1_zero} covers cases where the groups do not have the f.g.i.p. relative to the edge groups, which are out of reach via the traditional techniques in \cite{KarrassSolitar1970} and \cite[Theorem 5.3]{Wise_anInvitation}.

\bibliographystyle{alpha}
\bibliography{bib}

@article {AntolinJaikin_Hanna,
	AUTHOR = {Antol\'in, Yago and Jaikin-Zapirain, Andrei},
	TITLE = {The {H}anna {N}eumann conjecture for surface groups},
	JOURNAL = {Compos. Math.},
	FJOURNAL = {Compositio Mathematica},
	VOLUME = {158},
	YEAR = {2022},
	NUMBER = {9},
	PAGES = {1850--1877},
	ISSN = {0010-437X,1570-5846},
	MRCLASS = {20F67 (20C07 20E18 20J05)},
	MRNUMBER = {4496360},
	MRREVIEWER = {Martyn\ Quick},
	DOI = {10.1112/s0010437x22007709},
	URL = {https://doi.org/10.1112/s0010437x22007709},
}

@article {BaumslagBooneNeumann_Incoherence,
	AUTHOR = {Baumslag, Gilbert and Boone, W. W. and Neumann, B. H.},
	TITLE = {Some unsolvable problems about elements and subgroups of
	groups},
	JOURNAL = {Math. Scand.},
	FJOURNAL = {Mathematica Scandinavica},
	VOLUME = {7},
	YEAR = {1959},
	PAGES = {191--201},
	ISSN = {0025-5521,1903-1807},
	MRCLASS = {20.10},
	MRNUMBER = {163948},
	MRREVIEWER = {D.\ Tamari},
	DOI = {10.7146/math.scand.a-10572},
	URL = {https://doi.org/10.7146/math.scand.a-10572},
}

@article {Berberian82,
    AUTHOR = {Berberian, Sterling Khazaz},
     TITLE = {The maximal ring of quotients of a finite von {N}eumann algebra},
   JOURNAL = {Rocky Mountain J. Math.},
  FJOURNAL = {The Rocky Mountain Journal of Mathematics},
    VOLUME = {12},
      YEAR = {1982},
    NUMBER = {1},
     PAGES = {149--164},
      ISSN = {},
   MRCLASS = {16A08 (16A30 46L10)},
  MRNUMBER = {0649748},
MRREVIEWER = {David Handelman},
       DOI = {10.1216/RMJ-1982-12-1-149},
       URL = {https://projecteuclid.org/journals/rocky-mountain-journal-of-mathematics/volume-12/issue-1/The-maximal-ring-of-quotients-of-a-finite-Von-Neumann/10.1216/RMJ-1982-12-1-149.full},
}

@article {Bergman_Coprod,
    AUTHOR = {Bergman, George M.},
     TITLE = {Modules over coproducts of rings},
   JOURNAL = {Trans. Amer. Math. Soc.},
  FJOURNAL = {Transactions of the American Mathematical Society},
    VOLUME = {200},
      YEAR = {1974},
     PAGES = {1--32},
      ISSN = {0002-9947},
   MRCLASS = {16A64},
  MRNUMBER = {357502},
MRREVIEWER = {K. W. Roggenkamp},
       DOI = {10.2307/1997246},
       URL = {https://doi-org.ezproxy-prd.bodleian.ox.ac.uk/10.2307/1997246},
}

@article {CheegerGromov_Amen,
	AUTHOR = {Cheeger, Jeff and Gromov, Mikhael},
	TITLE = {{$L_2$}-cohomology and group cohomology},
	JOURNAL = {Topology},
	FJOURNAL = {Topology. An International Journal of Mathematics},
	VOLUME = {25},
	YEAR = {1986},
	NUMBER = {2},
	PAGES = {189--215},
	ISSN = {0040-9383},
	MRCLASS = {58G12 (20J05 22E41 53C20 58A14)},
	MRNUMBER = {837621},
	MRREVIEWER = {Avner\ Ash},
	DOI = {10.1016/0040-9383(86)90039-X},
	URL = {https://doi.org/10.1016/0040-9383(86)90039-X},
}

@article {Cohen_fgip,
	AUTHOR = {Cohen, D. E.},
	TITLE = {Subgroups of {HNN} groups},
	JOURNAL = {J. Austral. Math. Soc.},
	FJOURNAL = {Journal of the Australian Mathematical Society},
	VOLUME = {17},
	YEAR = {1974},
	PAGES = {394--405},
	MRCLASS = {20F15},
	MRNUMBER = {450408},
	MRREVIEWER = {F.\ Levin},
}

@book{Cohn06FIR,
  title={Free Ideal Rings and Localization in General Rings},
  author={Cohn, Paul M.},
  isbn={9780511542794},
  lccn={},
  series={New Mathematical Monographs (3)},
  url={https://doi.org/10.1017/CBO9780511542794},
  year={2006},
  publisher={Cambridge University Press}
}

@misc{DLLRW_fgip,
	title         = {The finitely generated intersection property in fundamental groups of graphs of groups},
	author        = {Delgado, Jordi and Linton, Marco and Lopez de Gamiz Zearra, Jone and Roy, Malika and Weil, Pascal},
	year          = {2026},
	eprint        = {2512.12635},
	note          = {{\tt arXiv:2512.12635}},
	archiveprefix = {arXiv},
	primaryclass  = {math.GR},
	url           = {https://arxiv.org/abs/2512.12635}
}

@article {Dicks_HNN,
    AUTHOR = {Dicks, Warren},
     TITLE = {The {HNN} construction for rings},
   JOURNAL = {J. Algebra},
  FJOURNAL = {Journal of Algebra},
    VOLUME = {81},
      YEAR = {1983},
    NUMBER = {2},
     PAGES = {434--487},
      ISSN = {0021-8693},
   MRCLASS = {16A05 (16A54 16A60)},
  MRNUMBER = {700294},
MRREVIEWER = {L. G. Makar-Limanov},
       DOI = {10.1016/0021-8693(83)90198-9},
       URL = {https://doi-org.ezproxy-prd.bodleian.ox.ac.uk/10.1016/0021-8693(83)90198-9},
}

@article {Droms_coherence,
	AUTHOR = {Droms, Carl},
	TITLE = {Graph groups, coherence, and three-manifolds},
	JOURNAL = {J. Algebra},
	FJOURNAL = {Journal of Algebra},
	VOLUME = {106},
	YEAR = {1987},
	NUMBER = {2},
	PAGES = {484--489},
	ISSN = {0021-8693},
	MRCLASS = {57M15 (05C25 20F05 20F32 57N10)},
	MRNUMBER = {880971},
	MRREVIEWER = {R.\ Z.\ Goldstein},
	DOI = {10.1016/0021-8693(87)90010-X},
	URL = {https://doi.org/10.1016/0021-8693(87)90010-X},
}

@article {Eckmann_StrongBass,
    AUTHOR = {Eckmann, Beno},
     TITLE = {Idempotents in a complex group algebra, projective modules,
              and the von {N}eumann algebra},
   JOURNAL = {Arch. Math. (Basel)},
  FJOURNAL = {Archiv der Mathematik},
    VOLUME = {76},
      YEAR = {2001},
    NUMBER = {4},
     PAGES = {241--249},
      ISSN = {0003-889X,1420-8938},
   MRCLASS = {16S34 (16D50 19A31 20C07 22D25 46J05 46L80)},
  MRNUMBER = {1825003},
MRREVIEWER = {Takahiro\ Sudo},
       DOI = {10.1007/s000130050565},
       URL = {https://doi.org/10.1007/s000130050565},
}

@article{FeighnHandel_FreeByZCoherent,
	author     = {Feighn, Mark and Handel, Michael},
	title      = {Mapping tori of free group automorphisms are coherent},
	journal    = {Ann. of Math. (2)},
	fjournal   = {Annals of Mathematics. Second Series},
	volume     = {149},
	year       = {1999},
	number     = {3},
	pages      = {1061--1077},
	issn       = {0003-486X},
	mrclass    = {20F05 (20E06 20F34 57M07)},
	mrnumber   = {1709311},
	mrreviewer = {Michael L. Mihalik},
	doi        = {10.2307/121081},
	url        = {https://doi-org.ezproxy-prd.bodleian.ox.ac.uk/10.2307/121081}
}

@article{Fisher_freebyZ,
	author   = {Fisher, Sam P.},
	title    = {On the cohomological dimension of kernels of maps to $\mathbb{Z}$},
	journal  = {Geom. Topol.},
	fjournal = {Geometry \& Topology},
	volume   = {30},
	year     = {2026},
	number   = {1},
	pages    = {373--388},
	issn     = {1465-3060,1364-0380},
	mrclass  = {20F65 (16S34 20J05)},
	mrnumber = {5020388},
	doi      = {10.2140/gt.2026.30.373},
	url      = {https://doi.org/10.2140/gt.2026.30.373}
}

@misc{FisherLintonPeralta_Coherence,
	title         = {Coherent {RFRS} groups},
	author        = {Fisher, Sam P. and S\'anchez-Peralta, Pablo},
	year          = {2026},
	eprint        = {2603.16763},
	note          = {{\tt arXiv:2603.16763}. With an appendix by Marco Linton},
	archiveprefix = {arXiv},
	primaryclass  = {math.GR},
	url           = {https://arxiv.org/abs/2603.16763}
}

@article {Gab02,
    AUTHOR = {Gaboriau, Damien},
     TITLE = {Invariants $l^2$ de relations d'équivalence et de groupes},
   JOURNAL = {Publ. Math. Inst. Hautes \'Etudes Sci.},
  FJOURNAL = {Publications Math\'ematiques. Institut de Hautes \'Etudes Scientifiques},
    VOLUME = {95},
      YEAR = {2002},
    NUMBER = {},
     PAGES = {93--150},
      ISSN = {},
   MRCLASS = {22D40 (22F10 28D15 37A15 37A20)},
  MRNUMBER = {1953191},
MRREVIEWER = {Bachir Bekka},
       DOI = {10.1007/s102400200002},
       URL = {https://doi.org/10.1007/s102400200002},
}

@book {GoodearlvNr,
    AUTHOR = {Goodearl, K. R.},
     TITLE = {Von {N}eumann regular rings},
   EDITION = {Second},
 PUBLISHER = {Robert E. Krieger Publishing Co., Inc., Malabar, FL},
      YEAR = {1991},
     PAGES = {xviii+412},
      ISBN = {0-89464-632-X},
   MRCLASS = {16E50},
  MRNUMBER = {1150975},
MRREVIEWER = {Carolyn\ Anne\ Dean},
}

@article {HagenWise_Hierarchy,
	AUTHOR = {Hagen, Mark and Wise, Daniel T.},
	TITLE = {Special groups with an elementary hierarchy are virtually
	free-by-{$\mathbb Z$}},
	JOURNAL = {Groups Geom. Dyn.},
	FJOURNAL = {Groups, Geometry, and Dynamics},
	VOLUME = {4},
	YEAR = {2010},
	NUMBER = {3},
	PAGES = {597--603},
	ISSN = {1661-7207,1661-7215},
	MRCLASS = {20F67 (20F36)},
	MRNUMBER = {2653976},
	MRREVIEWER = {Fran\c cois\ Dahmani},
	DOI = {10.4171/GGD/96},
	URL = {https://doi.org/10.4171/GGD/96},
}

@article {Howson_fgip,
	AUTHOR = {Howson, A. G.},
	TITLE = {On the intersection of finitely generated free groups},
	JOURNAL = {J. London Math. Soc.},
	FJOURNAL = {The Journal of the London Mathematical Society},
	VOLUME = {29},
	YEAR = {1954},
	PAGES = {428--434},
	ISSN = {0024-6107,1469-7750},
	MRCLASS = {20.0X},
	MRNUMBER = {65557},
	MRREVIEWER = {Don\ Higman},
	DOI = {10.1112/jlms/s1-29.4.428},
	URL = {https://doi.org/10.1112/jlms/s1-29.4.428},
}

@article {Jaikin_l2rigid,
	AUTHOR = {Jaikin-Zapirain, Andrei},
	TITLE = {Free groups are {$L^{2}$}-subgroup rigid},
	JOURNAL = {J. Eur. Math. Soc.},
	FJOURNAL = {Journal of the European Mathematical Society},
	VOLUME = {},
	YEAR = {2026},
	NOTE = {published online first},
	NUMBER = {},
	PAGES = {},
	ISSN = {},
	MRCLASS = {},
	MRNUMBER = {},
	MRREVIEWER = {},
	DOI = {10.4171/JEMS/1831},
	URL = {},
}

@article {JaikinLinton_oneRelCoherence,
	AUTHOR = {Jaikin-Zapirain, Andrei and Linton, Marco},
	TITLE = {On the coherence of one-relator groups and their group
	algebras},
	JOURNAL = {Ann. of Math. (2)},
	FJOURNAL = {Annals of Mathematics. Second Series},
	VOLUME = {201},
	YEAR = {2025},
	NUMBER = {3},
	PAGES = {909--959},
	ISSN = {0003-486X,1939-8980},
	MRCLASS = {20E07 (20E08 20J05)},
	MRNUMBER = {4899802},
	MRREVIEWER = {Stefan\ Kohl},
	DOI = {10.4007/annals.2025.201.3.4},
	URL = {https://doi.org/10.4007/annals.2025.201.3.4},
}

@article {JaikinLopez_Atiyah,
    AUTHOR = {Jaikin-Zapirain, Andrei and L\'{o}pez-{\'{A}}lvarez, Diego},
     TITLE = {The strong {A}tiyah and {L}\"{u}ck approximation conjectures for
              one-relator groups},
   JOURNAL = {Math. Ann.},
  FJOURNAL = {Mathematische Annalen},
    VOLUME = {376},
      YEAR = {2020},
    NUMBER = {3-4},
     PAGES = {1741--1793},
      ISSN = {0025-5831},
   MRCLASS = {20F05 (16K40 16S34)},
  MRNUMBER = {4081128},
MRREVIEWER = {Shoumin Liu},
       DOI = {10.1007/s00208-019-01926-0},
       URL = {https://doi.org/10.1007/s00208-019-01926-0},
}

@misc{JaikinKudlinskaSanchez_Thurston,
	title         = {Thurston norm, polytopes and splitting complexity},
	author        = {Jaikin-Zapirain, Andrei and Kudlinska, Monika and S\'anchez-Peralta, Pablo},
	year          = {2026},
	eprint        = {2606.31774},
	note          = {{\tt arXiv:2606.31774}},
	archiveprefix = {arXiv},
	primaryclass  = {math.GR, math.GT},
	url           = {https://arxiv.org/abs/2606.31774}
}

@article{KarrassSolitar1970,
	AUTHOR = {Karrass, A. and Solitar, D.},
	TITLE = {The subgroups of a free product of two groups with an
	amalgamated subgroup},
	JOURNAL = {Trans. Amer. Math. Soc.},
	FJOURNAL = {Transactions of the American Mathematical Society},
	VOLUME = {150},
	YEAR = {1970},
	PAGES = {227--255},
	ISSN = {0002-9947,1088-6850},
	MRCLASS = {20.52},
	MRNUMBER = {260879},
	MRREVIEWER = {Hanna\ Neumann},
	DOI = {10.2307/1995492},
	URL = {https://doi.org/10.2307/1995492},
}

@article {KM_limit,
	AUTHOR = {Kharlampovich, O. and Myasnikov, A.},
	TITLE = {Irreducible affine varieties over a free group. {I}.
	{I}rreducibility of quadratic equations and {N}ullstellensatz},
	JOURNAL = {J. Algebra},
	FJOURNAL = {Journal of Algebra},
	VOLUME = {200},
	YEAR = {1998},
	NUMBER = {2},
	PAGES = {472--516},
	ISSN = {0021-8693,1090-266X},
	MRCLASS = {20E10},
	MRNUMBER = {1610660},
	DOI = {10.1006/jabr.1997.7183},
	URL = {https://doi.org/10.1006/jabr.1997.7183},
}

@article {KielakLinton_FbyZ,
	AUTHOR = {Kielak, Dawid and Linton, Marco},
	TITLE = {Virtually free-by-cyclic groups},
	JOURNAL = {Geom. Funct. Anal.},
	FJOURNAL = {Geometric and Functional Analysis},
	VOLUME = {34},
	YEAR = {2024},
	NUMBER = {5},
	PAGES = {1580--1608},
	ISSN = {1016-443X,1420-8970},
	MRCLASS = {20E07 (20F05 20F06 20J05)},
	MRNUMBER = {4792841},
	MRREVIEWER = {Sam\ Shepherd},
	DOI = {10.1007/s00039-024-00687-6},
	URL = {https://doi.org/10.1007/s00039-024-00687-6},
}

@article {KrophollerWalsh_Incoh,
	AUTHOR = {Kropholler, Robert P. and Walsh, Genevieve S.},
	TITLE = {Incoherence and fibering of many free-by-free groups},
	JOURNAL = {Ann. Inst. Fourier (Grenoble)},
	FJOURNAL = {Universit\'e{} de Grenoble. Annales de l'Institut Fourier},
	VOLUME = {72},
	YEAR = {2022},
	NUMBER = {6},
	PAGES = {2385--2397},
	ISSN = {0373-0956,1777-5310},
	MRCLASS = {20F65},
	MRNUMBER = {4500359},
	MRREVIEWER = {Kevin\ D.\ Schreve},
	DOI = {10.5802/aif.3494},
	URL = {https://doi.org/10.5802/aif.3494},
}

@article {LewinAugmen,
    AUTHOR = {Lewin, Jacques},
     TITLE = {On the intersection of augmentation ideals},
   JOURNAL = {J. Algebra},
  FJOURNAL = {Journal of Algebra},
    VOLUME = {16},
      YEAR = {1970},
     PAGES = {519--522},
      ISSN = {0021-8693},
   MRCLASS = {20.52},
  MRNUMBER = {274596},
MRREVIEWER = {Stephen\ Meskin},
       DOI = {10.1016/0021-8693(70)90005-0},
       URL = {https://doi.org/10.1016/0021-8693(70)90005-0},
}

@incollection {LinnellZeroDivc,
    AUTHOR = {Linnell, Peter A.},
     TITLE = {Analytic versions of the zero divisor conjecture},
 BOOKTITLE = {Geometry and cohomology in group theory ({D}urham, 1994)},
    SERIES = {London Math. Soc. Lecture Note Ser.},
    VOLUME = {252},
     PAGES = {209--248},
 PUBLISHER = {Cambridge Univ. Press, Cambridge},
      YEAR = {1998},
      ISBN = {0-521-63556-X},
   MRCLASS = {20C07 (43A99 46L99 46M20)},
  MRNUMBER = {1709960},
       DOI = {10.1017/CBO9780511666131.015},
       URL = {https://doi.org/10.1017/CBO9780511666131.015},
}

@incollection {LinnellLuckSchick_OreCond,
    AUTHOR = {Linnell, Peter A. and L{\"u}ck, Wolfgang and Schick, Thomas},
     TITLE = {The Ore condition, affiliated operators, and the lamplighter group},
 BOOKTITLE = {High-dimensional manifold topology},
    SERIES = {},
    VOLUME = {},
PUBLISHER = {World Scientific Publishing Co., Inc., River Edge, NJ},
      YEAR = {2003},
     PAGES = {315--321},
   MRCLASS = {16U20 46L10},
  MRNUMBER = {2048726},
MRREVIEWER = {Anatolii V. Tushev},
}

@incollection {Linnell_localizations,
	AUTHOR = {Linnell, Peter A.},
	TITLE = {Noncommutative localization in group rings},
	BOOKTITLE = {Non-commutative localization in algebra and topology},
	SERIES = {London Math. Soc. Lecture Note Ser.},
	VOLUME = {330},
	PAGES = {40--59},
	PUBLISHER = {Cambridge Univ. Press, Cambridge},
	YEAR = {2006},
	ISBN = {978-0-521-68160-5; 0-521-68160-X},
	MRCLASS = {16S34 (16S10 20C07)},
	MRNUMBER = {2222481},
	MRREVIEWER = {Mykola\ Ya.\ Komarnitski\u i},
	DOI = {10.1017/CBO9780511526381.010},
	URL = {https://doi.org/10.1017/CBO9780511526381.010},
}

@book {Luck02,
    AUTHOR = {L{\"u}ck, Wolfgang},
     TITLE = {{$L\sp 2$}-invariants: theory and applications to geometry and
              {$K$}-theory},
  PUBLISHER = {Springer-Verlag},
   ADDRESS = {Berlin},
      YEAR = {2002},
     PAGES = {xvi+595},
      ISBN = {3-540-43566-2},
   MRCLASS = {58J22 (19K56 46L80 57Q10 57R20 58J52)},
  MRNUMBER = {2003m:58033},
MRREVIEWER = {Thomas Schick},
}

@article {SP_L2,
	AUTHOR = {S\'anchez-Peralta, Pablo},
	TITLE = {On vanishing criteria of {$L^2$}-{B}etti numbers of groups},
	JOURNAL = {Groups Geom. Dyn.},
	FJOURNAL = {Groups, Geometry and Dynamics},
	VOLUME = {},
	YEAR = {2025},
	NUMBER = {},
	PAGES = {published online first},
	ISSN = {},
	MRCLASS = {20J05 (37A20 46L99)},
	MRNUMBER = {},
	DOI = {DOI 10.4171/GGD/860},
	URL = {https://doi.org/10.4171/GGD/860},
}

@article {SP_Atiyah,
	AUTHOR = {S\'anchez-Peralta, Pablo},
	TITLE = {Universal {L}ocalizations, {A}tiyah {C}onjectures and {G}raphs
	of {G}roups},
	JOURNAL = {Geom. Funct. Anal.},
	FJOURNAL = {Geometric and Functional Analysis},
	VOLUME = {35},
	YEAR = {2025},
	NUMBER = {3},
	PAGES = {842--876},
	ISSN = {1016-443X,1420-8970},
	MRCLASS = {20F65 (16S85 19A49 19B99 20C07)},
	MRNUMBER = {4915744},
	DOI = {10.1007/s00039-025-00710-4},
	URL = {https://doi.org/10.1007/s00039-025-00710-4},
}

@article {SchickIntegrality,
    AUTHOR = {Schick, Thomas},
     TITLE = {Erratum: ``{I}ntegrality of {$L^2$}-{B}etti numbers''},
   JOURNAL = {Math. Ann.},
  FJOURNAL = {Mathematische Annalen},
    VOLUME = {322},
      YEAR = {2002},
    NUMBER = {2},
     PAGES = {421--422},
      ISSN = {0025-5831},
   MRCLASS = {55N25 (16S34 46L99 58J22)},
  MRNUMBER = {1894160},
MRREVIEWER = {Warren Dicks},
       DOI = {10.1007/s002080100282},
       URL = {https://doi.org/10.1007/s002080100282},
}

@article {Scott_3mfldCoherence,
    AUTHOR = {Scott, G. P.},
     TITLE = {Finitely generated {$3$}-manifold groups are finitely
              presented},
   JOURNAL = {J. London Math. Soc. (2)},
  FJOURNAL = {Journal of the London Mathematical Society. Second Series},
    VOLUME = {6},
      YEAR = {1973},
     PAGES = {437--440},
      ISSN = {0024-6107,1469-7750},
   MRCLASS = {55A05},
  MRNUMBER = {380763},
MRREVIEWER = {J.\ S.\ Birman},
       DOI = {10.1112/jlms/s2-6.3.437},
       URL = {https://doi.org/10.1112/jlms/s2-6.3.437},
}

@article {Sela_Limit,
	AUTHOR = {Sela, Zlil},
	TITLE = {Diophantine geometry over groups. {I}. {M}akanin-{R}azborov
	diagrams},
	JOURNAL = {Publ. Math. Inst. Hautes \'Etudes Sci.},
	FJOURNAL = {Publications Math\'ematiques. Institut de Hautes \'Etudes
	Scientifiques},
	VOLUME = {93},
	NUMBER = {},
	YEAR = {2001},
	PAGES = {31--105},
	ISSN = {0073-8301,1618-1913},
	MRCLASS = {20F65 (20E05 20E18 20E26)},
	MRNUMBER = {1863735},
	MRREVIEWER = {Jos\'e\ Burillo},
	DOI = {10.1007/s10240-001-8188-y},
	URL = {https://doi.org/10.1007/s10240-001-8188-y},
}

@book {Serre_arbres,
    AUTHOR = {Serre, Jean-Pierre},
     TITLE = {Arbres, amalgames, {${\rm SL}_{2}$}},
    SERIES = {Ast\'{e}risque, No. 46},
      NOTE = {Avec un sommaire anglais,
              R\'{e}dig\'{e} avec la collaboration de Hyman Bass},
 PUBLISHER = {Soci\'{e}t\'{e} Math\'{e}matique de France, Paris},
      YEAR = {1977},
     PAGES = {189 pp. (1 plate)},
   MRCLASS = {20H10 (22E40)},
  MRNUMBER = {0476875},
MRREVIEWER = {E. Vinberg},
}

@article {Shalom_T,
	AUTHOR = {Shalom, Yehuda},
	TITLE = {Rigidity of commensurators and irreducible lattices},
	JOURNAL = {Invent. Math.},
	FJOURNAL = {Inventiones Mathematicae},
	VOLUME = {141},
	YEAR = {2000},
	NUMBER = {1},
	PAGES = {1--54},
	ISSN = {0020-9910,1432-1297},
	MRCLASS = {22E40 (20E08 20F65 20G10)},
	MRNUMBER = {1767270},
	MRREVIEWER = {Alain\ Valette},
	DOI = {10.1007/s002220000064},
	URL = {https://doi.org/10.1007/s002220000064},
}

@article {Wilton_Hall,
	AUTHOR = {Wilton, Henry},
	TITLE = {Hall's theorem for limit groups},
	JOURNAL = {Geom. Funct. Anal.},
	FJOURNAL = {Geometric and Functional Analysis},
	VOLUME = {18},
	YEAR = {2008},
	NUMBER = {1},
	PAGES = {271--303},
	ISSN = {1016-443X,1420-8970},
	MRCLASS = {20F65 (20E05 20E26)},
	MRNUMBER = {2399104},
	MRREVIEWER = {Vassilis\ Metaftsis},
	DOI = {10.1007/s00039-008-0657-8},
	URL = {https://doi.org/10.1007/s00039-008-0657-8},
}

@incollection{Wise_anInvitation,
	author     = {Wise, Daniel T.},
	title      = {An invitation to coherent groups},
	booktitle  = {What's next?---the mathematical legacy of {W}illiam {P}.
	{T}hurston},
	series     = {Ann. of Math. Stud.},
	volume     = {205},
	pages      = {326--414},
	publisher  = {Princeton Univ. Press, Princeton, NJ},
	year       = {2020},
	mrclass    = {20F65 (20E07 57M07)},
	mrnumber   = {4205645},
	mrreviewer = {Enric Ventura Capell},
	doi        = {10.2307/j.ctvthhdvv.16},
	url        = {https://doi-org.ezproxy-prd.bodleian.ox.ac.uk/10.2307/j.ctvthhdvv.16}
}

\end{document}